\documentclass[11pt,reqno]{amsart}
\usepackage[a4paper,margin=27mm]{geometry}
\usepackage{amsmath,amssymb,amsthm,mathtools,enumitem,booktabs,needspace}
\usepackage{xcolor}
\usepackage[colorlinks=true,linkcolor=blue!50!black,citecolor=blue!50!black,urlcolor=blue!50!black]{hyperref}
\hypersetup{pdftitle={Geometric positivity and local rigidity of Thurston sphere packings},pdfauthor={Xu Xu}}
\numberwithin{equation}{section}
\newtheorem{theorem}{Theorem}[section]
\newtheorem{proposition}[theorem]{Proposition}
\newtheorem{lemma}[theorem]{Lemma}
\newtheorem{corollary}[theorem]{Corollary}
\theoremstyle{definition}

\theoremstyle{remark}
\newtheorem{remark}[theorem]{Remark}
\newtheorem{example}[theorem]{Example}
\newcommand{\R}{\mathbb R}
\newcommand{\HH}{\mathbb H}
\newcommand{\one}{\mathbf 1}
\newcommand{\calT}{\mathcal T}
\newcommand{\calE}{\mathcal E}
\newcommand{\calA}{\mathcal A}
\newcommand{\ip}[2]{\langle #1,#2\rangle_L}
\newcommand{\Area}{\operatorname{Area}}
\newcommand{\AreaL}{\operatorname{Area}_L}
\newcommand{\Vol}{\operatorname{Vol}}
\newcommand{\conv}{\operatorname{conv}}
\newcommand{\cone}{\operatorname{cone}}
\newcommand{\diag}{\operatorname{diag}}
\newcommand{\Hess}{\operatorname{Hess}}
\newcommand{\rank}{\operatorname{rank}}
\newcommand{\intr}{\operatorname{int}}
\newcommand{\Qhat}{\widehat Q}
\newcommand{\Chat}{\widehat C}
\newcommand{\Ahat}{\widehat A}
\newcommand{\bhat}{\widehat b}
\newcommand{\ext}{\mathrm{ext}}
\allowdisplaybreaks[2]

\title[Local rigidity of Thurston sphere packings]{Geometric positivity and local rigidity of Thurston sphere packings on 3-manifolds}
\author{Xu Xu, Chao Zheng}
\address{School of Mathematics and Statistics, Wuhan University, Wuhan 430072, P. R. China}
\email{xuxu2@whu.edu.cn}
\address{International Center for Mathematical Research (BICMR), Beijing (Peking) University, Beijing, 100871, P.R. China}
\email{czheng@whu.edu.cn}
\date{December 15, 2026}

\begin{document}
\begin{abstract}
We prove local rigidity for Euclidean and hyperbolic Thurston sphere packings on closed triangulated three-manifolds with arbitrary prescribed nonobtuse intersection angles. The main step is a geometric positivity theorem for the local curvature variation matrix of a nondegenerate tetrahedron. In the Euclidean case, we compare the signed orthogonal dual with the actual power cells clipped by the tetrahedron. An exact boundary correction expresses the signed quadratic form as a nonnegative graph form plus nonnegative face terms, with constants as its entire kernel. In the hyperbolic case, spacelike support planes in Minkowski space give a corresponding comparison with a strictly positive graph form. This construction also applies when the common dual point is spacelike. Standard angle variation identities then yield infinitesimal and local rigidity with respect to edge curvatures, modulo scaling in the Euclidean case. At a metric satisfying $K_{ij}\sin^2\Phi_{ij}\geq0$ on every edge, the variational scalar curvature locally determines the radii, again modulo Euclidean scaling. No face-angle sum condition or constant-angle hypothesis is imposed.
\end{abstract}
\maketitle

\section{Introduction}\label{sec:intro}

Sphere packings on triangulated three-manifolds provide a finite-dimensional setting in which to study discrete conformal geometry and curvature rigidity. The tangential model introduced by Cooper and Rivin~\cite{CR} assigns positive radii to vertices and sets the edge length equal to the sum of the endpoint radii. Thurston sphere packings allow the spheres to intersect with prescribed nonobtuse angles. The resulting rigidity problem asks whether curvature determines the radii, with the unavoidable scaling ambiguity in Euclidean geometry.

Variational formulas connect this problem to the sign of a local matrix on each tetrahedron. Glickenstein~\cite{Glick} expressed Euclidean conformal angle variations in terms of signed orthogonal dual areas. He and Xu~\cite{HX} proved local rigidity for Euclidean Thurston sphere packings under additional restrictions on the intersection angles. He, Xu, and Zheng~\cite{HXZ} established hyperbolic angle variation identities and corresponding rigidity results under face-weight or constant-angle assumptions. Global rigidity for the tangential model was proved by Xu~\cite{XuGlobal}.

The difficulty in removing the angle restrictions is geometric. Even for a nondegenerate tetrahedron with nonobtuse intersection angles, its common dual point may lie outside the tetrahedron. Some signed dual areas may then be negative. Consequently, the relevant local matrix need not be an $M$-matrix, and its sign cannot be checked edge by edge. Geometric determinant formulas for finite volume Laplacians were developed by Doehrman and Glickenstein~\cite{DG}. We instead obtain exact quadratic-form identities by comparing a signed dual with an actual convex dual and accounting for their boundary discrepancy.

Let $(M,\calT)$ be a closed connected three-manifold with a finite simplicial triangulation. Write $V,E,F,T$ for its vertices, edges, triangular faces, and tetrahedra. Fix weights $\eta_{ij}=\cos\Phi_{ij}\in[0,1]$ on the edges. A positive radius vector $r=(r_i)_{i\in V}$ determines lengths by
\begin{equation}\label{eq:lengths}
 l_{ij}=\sqrt{r_i^2+r_j^2+2\eta_{ij}r_ir_j}
 \quad\text{or}\quad
 \cosh l_{ij}=\cosh r_i\cosh r_j+\eta_{ij}\sinh r_i\sinh r_j,
\end{equation}
in Euclidean or hyperbolic geometry, respectively. The admissible space $\Omega$ consists of those radius vectors for which each tetrahedron is nondegenerate; hyperbolic tetrahedra are compact. We always work in $\Omega$.

For each tetrahedron, order the six weights as $12,13,14,23,24,34$. As in~\cite{HX,HXZ}, exclude
\begin{equation}\label{eq:exceptional}
 \mathcal S=\{(1,0,0,0,0,1),(0,1,0,0,1,0),(0,0,1,1,0,0)\}.
\end{equation}
These are exceptional sextuples, rather than excluded values for an individual angle. The exclusion does not mean that every positive radius vector is admissible. In particular, the current metric is always required to be nondegenerate.

Let $\beta_{ij}^{\sigma}$ be the inner dihedral angle along $ij$ in $\sigma$. The edge curvature and the variational scalar curvature are
\begin{equation}\label{eq:curvatures}
 K_{ij}=2\pi-\sum_{\sigma\supset ij}\beta_{ij}^{\sigma},
 \qquad
 K_i=\sum_{j\sim i}K_{ij}\frac{\partial l_{ij}}{\partial r_i}.
\end{equation}
Each unoriented edge is counted once throughout. Here $K_i$ is the variational scalar curvature used in~\cite{HX,HXZ}; for tangential packings it equals the solid-angle deficit. We use $\mathcal R(r)=(K_{ij})_{ij\in E}$ and $\mathcal K(r)=(K_i)_{i\in V}$ for the two curvature maps.

\begin{theorem}[Local rigidity]\label{thm:rigidity}
Let $\Phi:E\to[0,\pi/2]$ be fixed, with the exceptional sextuples~\eqref{eq:exceptional} excluded on every tetrahedron, and let $r^0\in\Omega$.
\begin{enumerate}[label=\textup{(\roman*)},leftmargin=*]
 \item In Euclidean geometry,
 \[
  \ker D\mathcal R(r^0)=\R r^0.
 \]
 After fixing $\sum_i r_i$, the edge curvature map is locally injective.
 \item In hyperbolic geometry, $D\mathcal R(r^0)$ is injective, and the edge curvature map is locally injective.
 \item If
 \begin{equation}\label{eq:curvaturecondition}
 K_{ij}(r^0)\sin^2\Phi_{ij}\geq0\qquad(ij\in E),
 \end{equation}
 then $\mathcal K$ locally determines the radii up to scaling in Euclidean geometry, and determines the radii without an ambiguity in hyperbolic geometry.
\end{enumerate}
\end{theorem}

The first two statements require no curvature sign condition. In the third statement, the condition is imposed only at the base metric. Edges with $\Phi_{ij}=0$ impose no sign restriction on $K_{ij}$. In particular, the tangential local rigidity statements are included.

We explain the matrix statement behind the theorem. For one tetrahedron $\sigma$, set
\begin{equation}\label{eq:localmatrix}
 L_\sigma=\left(\frac{\partial l_e}{\partial r_i}\right)_{e\subset\sigma,\ i\in\sigma}
 \in\R^{6\times4},\qquad
 J_\sigma=\left(\frac{\partial\beta_e}{\partial l_f}\right)_{e,f\subset\sigma},
 \qquad \calA_\sigma=L_\sigma^TJ_\sigma L_\sigma.
\end{equation}
The radius variables in this definition are the same in both geometries. In particular, this convention differs from a logarithmic-radius Jacobian by the appropriate diagonal factors.

\begin{theorem}[Local matrix sign]\label{thm:matrix}
For every nondegenerate Thurston tetrahedron with $\eta_{ij}\in[0,1]$, the matrix $\calA_\sigma$ is symmetric. It is negative semidefinite with kernel $\R r_\sigma$ in Euclidean geometry, and strictly negative definite in hyperbolic geometry.
\end{theorem}

The proof has two parallel parts. In Euclidean geometry, an affine interpolation of the vertex data turns the boundary discrepancy of two power partitions into a normal square. In hyperbolic geometry, we replace the four vertices by four spacelike support planes in Minkowski space. Signed and convex duals can then be compared by ordinary flux identities inside those planes. On each boundary face, an area-vector identity gives a nonnegative correction consisting of two squares. The factors $\cosh l_{ij}-1>0$ make the hyperbolic graph form strictly positive.

Sections~\ref{sec:prelim} and~\ref{sec:euclidean} establish the conventions and the Euclidean comparison. Section~\ref{sec:hyperbolic} proves the hyperbolic comparison, including the case of a spacelike common dual point. Section~\ref{sec:rigidity} deduces Theorem~\ref{thm:rigidity}. Section~\ref{sec:examples} gives examples illustrating the signed areas and the location of the hyperbolic dual point.

\medskip
\noindent\textbf{Acknowledgments.}
The research of Xu Xu is supported by the National Natural Science Foundation of China under Grant No.~12471057 and the Hubei Provincial Natural Science Fund for Outstanding Research Groups under Grant No.~2026AFA008. The research of Chao Zheng is supported by the China National Postdoctoral Program for Innovative Talents under Grant No.~BX20250068.

\medskip
\noindent\textbf{AI statement.}
ChatGPT was used under the direction of the authors to assist with exploring relevant research topics, English-language editing, and LaTeX formatting.
The authors developed the mathematical ideas and results and take full responsibility for the content of the manuscript.

\section{Variational conventions and geometric nondegeneracy}\label{sec:prelim}

The set of nondegenerate edge lengths of a tetrahedron is open. Thus $\Omega$ is open and both curvature maps are smooth on $\Omega$. Euclidean admissibility is invariant under a common positive scaling. We neither assume nor need convexity or connectedness of the entire admissible space.

The Schlaefli identities, with inner dihedral angles, are
\begin{equation}\label{eq:Schlaefli}
 \sum_{e\subset\sigma}l_e\,d\beta_e=0
 \quad\text{in }\R^3,
 \qquad
 d\Vol(\sigma)=-\frac12\sum_{e\subset\sigma}l_e\,d\beta_e
 \quad\text{in }\HH^3.
\end{equation}
Taking an exterior derivative shows that $J_\sigma$ is symmetric. This gives the symmetry of $\calA_\sigma$ without a sign assertion about $J_\sigma$ itself.

For a Euclidean tetrahedron, let $O$ be its common power center and let $A^0_{ij}$ be the signed orthogonal dual area of the edge $ij$, defined precisely in Section~\ref{sec:euclidean}. Set
\begin{equation}\label{eq:EuclideanQ}
 Q_{ij}=-\frac{A^0_{ij}}{l_{ij}}\quad(i\ne j),\qquad
 Q_{ii}=\sum_{j\ne i}\frac{A^0_{ij}}{l_{ij}},
 \qquad R=\diag(r_i^{-1}).
\end{equation}
Glickenstein's conformal angle variation formula~\cite[Theorem~31]{Glick}, in the form used in~\cite[Theorem~4.1]{HX}, gives
\begin{equation}\label{eq:Euclideanvariation}
 \calA_\sigma=-2RQR.
\end{equation}
Indeed, if $s_i=\log r_i$ and $D=\partial l/\partial s=L_\sigma R^{-1}$, that formula reads $D^TJ_\sigma D=-2Q$.

For a hyperbolic tetrahedron put $s_i=\sinh r_i$, $S=\diag(s_i)$, and
\begin{equation}\label{eq:hyperbolicC}
 C=-S\calA_\sigma S.
\end{equation}
The general angle variation identities of He--Xu--Zheng~\cite[Theorem~3.6]{HXZ} identify $C$ with a Minkowski signed-dual matrix. We verify its exact area interpretation in Lemma~\ref{lem:hyperbolicidentification}. That identification is used independently of the definiteness results in~\cite{HXZ}.

\begin{remark}\label{rem:nondegenerate}
The exclusions~\eqref{eq:exceptional} belong to the admissible-space analysis of~\cite{HX,HXZ}. The present proofs additionally use actual nondegeneracy: it makes the Euclidean affine interpolant unique, makes the four hyperbolic vertex vectors linearly independent, and gives positive tetrahedral heights. In the hyperbolic construction it also makes each three-vertex span Lorentzian and each vertex support plane spacelike. No argument is made at a degenerate tetrahedron.
\end{remark}

\section{Euclidean power cells and a boundary correction}\label{sec:euclidean}

\subsection{Signed dual areas and the projection condition}

Let $T=\conv\{v_1,v_2,v_3,v_4\}\subset\R^3$ be a nondegenerate weighted tetrahedron. Its power functions are
\[
 \pi_i(x)=|x-v_i|^2-r_i^2.
\]
The common power center $O$ is the unique solution of $\pi_i(O)=\pi_j(O)$ for all $i,j$. Denote by $o_{ij}$ its orthogonal projection onto the line $v_iv_j$, and by $o_k$ its projection onto the plane of the opposite face $F_k$. These are the edge and face power centers.

Write $F_k\subset\{x:n_k\cdot x=\gamma_k\}$, where $n_k$ is the exterior unit normal. Set
\begin{equation}\label{eq:Eheights}
 H_k=\gamma_k-n_k\cdot O,\qquad
 t_k=\gamma_k-n_k\cdot v_k>0,\qquad
 d_{ij}=\frac{(O-v_i)\cdot(v_j-v_i)}{l_{ij}}.
\end{equation}
Within a triangular face $ijk$, let $h_{ij,k}$ be the signed distance of its power center to the edge $ij$, positive on the side containing $v_k$. We first impose the geometric condition
\begin{equation}\label{eq:projectioncondition}
 0<d_{ij}<l_{ij},\qquad h_{ij,k}\geq0
 \quad\text{for all distinct }i,j,k.
 \tag{P}
\end{equation}
Thus the edge centers are interior to their edges and every face center belongs to its closed triangular face. Zero face-to-edge distances are allowed. No sign is imposed on the four $H_k$.

For complementary pairs $\{i,j\}$ and $\{k,l\}$ define
\begin{equation}\label{eq:Esignedarea}
 A^0_{ij}=\frac12\bigl(h_{ij,k}H_l+h_{ij,l}H_k\bigr).
\end{equation}
This is the signed area of the orthogonal dual quadrilateral with vertices $o_{ij},o_l,O,o_k$. Define $Q$ by~\eqref{eq:EuclideanQ}. It has zero row sums, and
\begin{equation}\label{eq:Esignedenergy}
 u^TQu=\sum_{i<j}\frac{A^0_{ij}}{l_{ij}}(u_i-u_j)^2.
\end{equation}
The coefficients on the right may have either sign.

\begin{proposition}\label{prop:Epackingprojection}
Every nondegenerate Euclidean Thurston tetrahedron with $\eta_{ij}\in[0,1]$ satisfies~\eqref{eq:projectioncondition}.
\end{proposition}
\begin{proof}
The power equations and~\eqref{eq:lengths} give
\begin{equation}\label{eq:Edpositive}
 d_{ij}=\frac{l_{ij}^2+r_i^2-r_j^2}{2l_{ij}}
 =\frac{r_i(r_i+\eta_{ij}r_j)}{l_{ij}}>0,
 \qquad d_{ij}+d_{ji}=l_{ij}.
\end{equation}
Let $B_{ijk}>0$ be the area of face $ijk$ and $\theta_i$ its angle at $i$. Orthogonal coordinates in that face give
\[
 h_{ij,k}=\frac{d_{ik}-d_{ij}\cos\theta_i}{\sin\theta_i}.
\]
Substitution of~\eqref{eq:Edpositive} and the cosine law yields
\begin{align}\label{eq:Ehpositive}
 2l_{ij}B_{ijk}h_{ij,k}
 ={}&r_i^2r_j^2(1-\eta_{ij}^2)
 +r_i^2r_jr_k(\eta_{jk}+\eta_{ij}\eta_{ik})\notag\\
 &+r_ir_j^2r_k(\eta_{ik}+\eta_{ij}\eta_{jk})\geq0.
\end{align}
All factors have the asserted signs. This also proves the claim when a face center lies on an edge.
\end{proof}

\subsection{Local face partitions and signed flux}

For $i\ne k$, let $B_i^k$ be the power region on $F_k$ obtained by comparing only the three vertices of that face. Under~\eqref{eq:projectioncondition}, if $F_k=ijl$, then
\begin{equation}\label{eq:Efacepatch}
 B_i^k=\conv\{v_i,o_{ij},o_k,o_{il}\}.
\end{equation}
To see this directly, the pairwise power bisectors pass through the face center and the corresponding edge center. At $o_{ij}$, the third face vertex $l$ does not dominate $i,j$, since
\begin{equation}\label{eq:Eedgecomparison}
 (v_l-v_i)\cdot(o_{ij}-O)=-a_{ij,l}h_{ij,l}\leq0,
\end{equation}
where $a_{ij,l}>0$ is the altitude of $v_l$ over the line $ij$. The same comparison at the endpoints and linearity along the edge show that the edge is divided only between its endpoints. The three face regions are therefore the quadrilaterals~\eqref{eq:Efacepatch}; they partition the face up to their boundaries. Set
\[
 b_i^k=\Area(B_i^k)\quad(i\ne k),\qquad b_k^k=0.
\]

\begin{lemma}[Signed flux]\label{lem:Esignedflux}
For arbitrary $u\in\R^4$, let $f$ be the unique affine function with $f(v_i)=u_i$ and put $g=\nabla f$. Then
\begin{equation}\label{eq:Esignedflux}
 (Qu)_i=\sum_k b_i^k\,g\cdot n_k.
\end{equation}
\end{lemma}
\begin{proof}
For each face containing $v_i$, split~\eqref{eq:Efacepatch} into the triangles $[v_i,o_{ij},o_k]$ and $[v_i,o_k,o_{il}]$, and cone them to $O$. Apply the zero flux identity for a constant vector field to the resulting six oriented tetrahedra. Their signed volumes use the sign of $H_k$. The base face vectors add to $b_i^kn_k$, even if $H_k<0$: in that case both the geometric outward normal and the chain multiplicity reverse.

Internal triangles cancel in pairs. For the edge $ij$, the remaining two triangles lie in its power bisector and have combined signed area $A^0_{ij}$. Their normal points toward $(v_j-v_i)/l_{ij}$. Hence
\begin{equation}\label{eq:Evectorflux}
 \sum_k b_i^kn_k+\sum_{j\ne i}\frac{A^0_{ij}}{l_{ij}}(v_j-v_i)=0.
\end{equation}
Pairing with $g$ proves~\eqref{eq:Esignedflux}. The argument is an identity of oriented area vectors, so a zero-volume piece causes no difficulty.
\end{proof}

\subsection{The clipped power cells}

Define the actual power cells
\begin{equation}\label{eq:Epowercells}
 P_i=\{x\in T:\pi_i(x)\leq\pi_j(x)\text{ for all }j\}.
\end{equation}
They are convex polytopes that partition $T$. Let
\begin{equation}\label{eq:Eactualareas}
 \Ahat_{ij}=\Area(P_i\cap P_j),\qquad
 \bhat_i^k=\Area(P_i\cap F_k),\qquad
 \Delta_k=\bhat_k^k.
\end{equation}
An intersection without a two-dimensional part has area zero. Let $\Qhat$ be the graph Laplacian with edge weights $\Ahat_{ij}/l_{ij}$.

The divergence theorem on $P_i$ gives the actual flux identity
\begin{equation}\label{eq:Eactualflux}
 (\Qhat u)_i=\sum_k\bhat_i^k\,g\cdot n_k,
\end{equation}
because the outward normal on an interface with $P_j$ is $(v_j-v_i)/l_{ij}$.

\begin{lemma}\label{lem:Econnected}
The graph with edges $ij$ for which $\Ahat_{ij}>0$ is connected. Consequently,
\[
 \Qhat\geq0,\qquad\ker\Qhat=\R\one.
\]
\end{lemma}
\begin{proof}
By~\eqref{eq:projectioncondition},
\[
 \pi_j(v_i)-\pi_i(v_i)=2l_{ij}d_{ij}>0.
\]
Every $P_i$ therefore has three-dimensional interior. Choose interior points of two cells and a path in $\intr T$ in general position relative to the finite polyhedral partition. It crosses only two-dimensional interfaces and avoids the edges and vertices of that partition. Thus the cells are connected through positive-area interfaces. Finally,
\[
 u^T\Qhat u=\sum_{i<j}\frac{\Ahat_{ij}}{l_{ij}}(u_i-u_j)^2
\]
vanishes precisely on vectors constant on each graph component.
\end{proof}

\subsection{The boundary moment identity}

\begin{lemma}\label{lem:Eboundary}
For each face,
\begin{equation}\label{eq:Emoment}
 m_k:=\sum_i(b_i^k-\bhat_i^k)v_i=t_k\Delta_kn_k.
\end{equation}
\end{lemma}
\begin{proof}
Define affine scores and their maxima by
\[
 L_i(x)=v_i\cdot(x-O),\qquad
 \phi(x)=\max_iL_i(x),\qquad
 \phi_k(x)=\max_{i\ne k}L_i(x).
\]
Since $\pi_j(x)-\pi_i(x)=-2(v_j-v_i)\cdot(x-O)$, maximizing a score is equivalent to minimizing power. On $F_k$, the two maxima describe the actual and local face partitions.

We first check that $\zeta_k=\phi-\phi_k$ vanishes on $\partial F_k$. On an edge $ij\subset F_k$, the score $L_k$ is strictly less than the endpoint score at $v_i,v_j$. At $o_{ij}$, formula~\eqref{eq:Eedgecomparison}, applied to the face $ijk$, gives $L_k\leq L_i=L_j$. On each of $[v_i,o_{ij}]$ and $[o_{ij},v_j]$, linearity gives
\[
 L_k\leq\max(L_i,L_j)\leq\phi_k.
\]
This holds on all three edges.

At almost every point of $F_k$, write $a(x)$ and $\widehat a(x)$ for the vertex vectors selected by the local and actual maximum. Put $\Pi_k=I-n_kn_k^T$. Then
\[
 m_k=\int_{F_k}(a-\widehat a)\,dA,
 \qquad
 \nabla_{F_k}\zeta_k=\Pi_k(\widehat a-a).
\]
Piecewise integration by parts is valid for the continuous piecewise affine function $\zeta_k$; the interior edge integrals cancel. Thus
\begin{equation}\label{eq:Etangent}
 \Pi_km_k=-\int_{F_k}\nabla_{F_k}\zeta_k\,dA
 =-\int_{\partial F_k}\zeta_k\nu\,ds=0,
\end{equation}
where $\nu$ is the outward conormal of the triangular boundary.

Outside $P_k\cap F_k$, the selected vertices agree. On $P_k\cap F_k$, the actual selected vertex is $v_k$ and the local selected vertex belongs to $F_k$. Hence the normal component of their difference is $t_k$, and
\[
 n_k\cdot m_k=t_k\Delta_k.
\]
Together with~\eqref{eq:Etangent}, this proves~\eqref{eq:Emoment}. All tie sets have zero face area: the score differences cannot vanish identically on $F_k$, as is seen at a face vertex from the strict endpoint inequalities.
\end{proof}

\begin{theorem}[Euclidean comparison]\label{thm:Ecomparison}
Under~\eqref{eq:projectioncondition}, for the affine interpolant $f$ of $u$,
\begin{equation}\label{eq:Equadratic}
 \quad
 u^TQu=\sum_{i<j}\frac{\Ahat_{ij}}{l_{ij}}(u_i-u_j)^2
 +\sum_{k=1}^4t_k\Delta_k(\nabla f\cdot n_k)^2.
 \quad
\end{equation}
In particular, $Q\geq0$, $\ker Q=\R\one$, and $\rank Q=3$.
\end{theorem}
\begin{proof}
Both face partitions cover the same face, so $\sum_i(b_i^k-\bhat_i^k)=0$. Write $f(x)=g\cdot x+\gamma$. Subtracting~\eqref{eq:Eactualflux} from~\eqref{eq:Esignedflux} and using Lemma~\ref{lem:Eboundary} yields
\begin{align*}
 u^T(Q-\Qhat)u
 &=\sum_k(g\cdot n_k)\sum_i(b_i^k-\bhat_i^k)u_i\\
 &=\sum_k(g\cdot n_k)(g\cdot m_k)
 =\sum_kt_k\Delta_k(g\cdot n_k)^2.
\end{align*}
The identity follows. Lemma~\ref{lem:Econnected} makes its first term positive on every nonconstant vector, while the correction vanishes on constants.
\end{proof}

\begin{corollary}\label{cor:Eminors}
For a Euclidean Thurston tetrahedron, $\calA_\sigma\leq0$ and $\ker\calA_\sigma=\R r_\sigma$. Every three-by-three principal submatrix of $Q$ is positive definite.
\end{corollary}
\begin{proof}
Use Proposition~\ref{prop:Epackingprojection}, Theorem~\ref{thm:Ecomparison}, and~\eqref{eq:Euclideanvariation}. For the principal submatrix assertion, extend a nonzero three-vector by a zero in the omitted coordinate. Its extension cannot be constant, so its $Q$-energy is strictly positive.
\end{proof}

\begin{remark}\label{rem:Erankone}
No classification of the position of $O$ is needed in the proof. If only $\Delta_4$ is nonzero and the orthogonal projection of $v_4$ to the plane of $F_4$ has barycentric coordinates $\lambda_1,\lambda_2,\lambda_3$, then~\eqref{eq:Equadratic} gives the more familiar rank-one formula
\[
 Q=\Qhat+\frac{\Delta_4}{t_4}\delta\delta^T,
 \qquad\delta=(-\lambda_1,-\lambda_2,-\lambda_3,1)^T.
\]
The uniform face formula avoids establishing this special configuration in advance.
\end{remark}

\section{Hyperbolic support planes and convex duals}\label{sec:hyperbolic}

\subsection{Support planes in Minkowski space}

Use the Lorentzian product
\[
 \ip XY=-X_0Y_0+X_1Y_1+X_2Y_2+X_3Y_3
\]
on $\R^{3,1}$ and the future hyperboloid model
\[
 \HH^3=\{X:\ip XX=-1,\ X_0>0\}.
\]
Let $v_i\in\HH^3$ be the vertices of a nondegenerate compact hyperbolic tetrahedron, so that
\[
 G_{ij}=-\ip{v_i}{v_j}=\cosh l_{ij}.
\]
The four vectors $v_i$ form a linear basis of $\R^{3,1}$. Put $c_i=\cosh r_i$, $s_i=\sinh r_i$, and define
\begin{equation}\label{eq:Hsupport}
 \Pi_i=\{X:-\ip X{v_i}=c_i\},\qquad
 \mathcal P=\bigcap_i\{X:-\ip X{v_i}\geq c_i\},\qquad
 \mathcal C=\cone(v_1,v_2,v_3,v_4).
\end{equation}
Each affine plane $\Pi_i$ is a Euclidean three-space with the induced Lorentzian metric, since its direction space is $v_i^\perp$. The cone $\mathcal C$ is a positive cone in the future timelike region, except at its apex.

Let $Z$ be the common point of the four $\Pi_i$. For a nonempty set of indices $I$, set $\mathcal U_I=\operatorname{span}\{v_i:i\in I\}$ and let $Z_I$ be the Lorentzian orthogonal projection of $Z$ to $\mathcal U_I$. These subspaces are nondegenerate, and
\begin{equation}\label{eq:Hpoles}
 Z_I\in\mathcal U_I,\qquad -\ip{Z_I}{v_i}=c_i\quad(i\in I),
 \qquad
 Z_I=\sum_{i\in I}(G_I^{-1}c_I)_i v_i.
\end{equation}
In particular, $Z_i=c_iv_i$. The common point $Z$ need not be timelike. All subsequent constructions use it as a vector in Minkowski space, without normalizing it to a hyperbolic point.

We use $\AreaL$ for the ordinary positive area induced on a spacelike affine two-plane. All hyperbolic dual areas below refer to this induced area, not to an area measured inside $\HH^3$.

\subsection{Low-dimensional poles and the edge barrier}

\begin{lemma}\label{lem:Hlowpoles}
For the lengths~\eqref{eq:lengths} with $\eta_{ij}\in[0,1]$, the following hold.
\begin{enumerate}[label=\textup{(\roman*)},leftmargin=*]
 \item $Z_{ij}$ belongs to the relative interior of $\cone(v_i,v_j)$.
 \item $Z_{ijk}$ belongs to the closed cone $\cone(v_i,v_j,v_k)$ and is future timelike.
 \item Every edge pole satisfies every other support inequality:
 \begin{equation}\label{eq:Hedgebarrier}
 -\ip{Z_{ij}}{v_k}\geq c_k\qquad(k\notin\{i,j\}).
 \end{equation}
\end{enumerate}
\end{lemma}
\begin{proof}
Write $L=\cosh l_{ij}>1$. Solving the two support equations gives
\begin{equation}\label{eq:Hedgepole}
 Z_{ij}=\frac{Lc_j-c_i}{L^2-1}v_i+
 \frac{Lc_i-c_j}{L^2-1}v_j.
\end{equation}
Both coefficients are positive, since
\begin{equation}\label{eq:Hstrict}
 Lc_i-c_j=s_i^2c_j+\eta_{ij}s_ic_is_j>0,
\end{equation}
and the analogous formula holds with $i,j$ interchanged.

For the face assertion, introduce
\begin{equation}\label{eq:HM}
 \kappa_i=\coth r_i,\qquad
 P_{ii}=-1,\quad P_{ij}=\eta_{ij}\ (i\ne j),\qquad
 M=P+\kappa\kappa^T,
 \qquad G=SMS.
\end{equation}
For $I=\{i,j,k\}$, set $\xi^I=M_I^{-1}\kappa_I$. Then
\begin{equation}\label{eq:Hfaceexpansion}
 Z_I=\sum_{a\in I}\frac{\xi_a^I}{s_a}v_a.
\end{equation}
A three-by-three cofactor expansion gives
\begin{equation}\label{eq:Hfacepositive}
 \xi_k^I=
 \frac{\kappa_i(\eta_{ij}\eta_{jk}+\eta_{ik})
 +\kappa_j(\eta_{jk}+\eta_{ij}\eta_{ik})
 +\kappa_k(1-\eta_{ij}^2)}{\det M_I}\geq0.
\end{equation}
The denominator is positive: $\det G_I>0$ for a nondegenerate hyperbolic triangle and $G_I=S_IM_IS_I$. Formula~\eqref{eq:Hfacepositive} is also the algebraic identity in~\cite[(59)]{HXZ}; its nonnegativity uses only $\eta\in[0,1]$. Cycling the indices proves the cone assertion. The coefficients cannot all vanish, so $Z_I$ is future timelike.

Finally, within $\mathcal U_{ijk}$ choose the unit spacelike vector $m$ orthogonal to $\mathcal U_{ij}$ with $\ip m{v_k}>0$. Orthogonal projection gives
\[
 Z_{ijk}-Z_{ij}=\tau m,\qquad
 \tau=\ip{Z_{ijk}}m=\frac{\xi_k^I}{s_k}\ip{v_k}m\geq0.
\]
Using the support equation at $v_k$ yields
\[
 -\ip{Z_{ij}}{v_k}-c_k
 =\ip{Z_{ijk}-Z_{ij}}{v_k}
 =\tau\ip m{v_k}\geq0.
\]
\end{proof}

\subsection{The signed area representation of the variation matrix}

Let $N_k$ be the outward unit spacelike normal to the opposite three-plane $\mathcal U_{\widehat k}$, chosen so that $\ip{N_k}{v_k}<0$. Here a hat denotes omission of that index. For complementary pairs $\{i,j\}$ and $\{k,l\}$, the four points
\[
 Z_{ij},\quad Z_{ijl},\quad Z,\quad Z_{ijk}
\]
lie in the spacelike affine two-plane $\Pi_i\cap\Pi_j$. Define $A^0_{ij}$ as the sum of the oriented areas of the two orthogonal triangles based at $Z_{ij}$. The sign of the triangle containing $Z_{ijl}$ uses the signed height $-\ip Z{N_k}$, and the other triangle uses $-\ip Z{N_l}$. Face-to-edge legs are nonnegative by Lemma~\ref{lem:Hlowpoles}. Thus $A^0_{ij}$ is a signed area, which may be negative.

\begin{lemma}[Identification with the curvature variation]\label{lem:hyperbolicidentification}
The matrix $C$ of~\eqref{eq:hyperbolicC} satisfies
\begin{equation}\label{eq:Hsignedmatrix}
 C_{ij}=-\frac{2A^0_{ij}}{\sinh l_{ij}}\quad(i\ne j),\qquad
 C_{ii}=\sum_{j\ne i}\frac{2A^0_{ij}}{\sinh l_{ij}}\cosh l_{ij}.
\end{equation}
\end{lemma}
\begin{proof}
We give the normalization calculation so that the area convention is explicit. In the notation~\eqref{eq:HM}, put
\begin{equation}\label{eq:HHh}
 H=M^{-1},\qquad h=H\kappa,\qquad q=-\det M>0,
 \qquad E_{ij}=-\det M_{ij}
 =\frac{\sinh^2l_{ij}}{s_i^2s_j^2}>0.
\end{equation}
Nondegeneracy gives $\det M_{\widehat k}>0$ and
\[
 H_{kk}=-\frac{\det M_{\widehat k}}q<0.
\]
For convenience write $\xi^{(k)}=M_{\widehat k}^{-1}\kappa_{\widehat k}$. The vectors $w_i=v_i/s_i$ have Gram matrix $-M$, and $Z=\sum_i h_iw_i$. Their dual basis gives
\begin{equation}\label{eq:Hnormalheight}
 N_k=\frac{\sum_jH_{kj}w_j}{\sqrt{-H_{kk}}},\qquad
 -\ip Z{N_k}=\frac{h_k}{\sqrt{-H_{kk}}}
 =h_k\sqrt{\frac q{\det M_{\widehat k}}}.
\end{equation}
In $\mathcal U_{\widehat k}$, the inward length from $Z_{ij}$ to $Z_{ijl}$ is
\begin{equation}\label{eq:Hfaceleg}
 \frac{\xi_l^{(k)}}{\sqrt{-(M_{\widehat k}^{-1})_{ll}}}
 =\xi_l^{(k)}\sqrt{\frac{\det M_{\widehat k}}{E_{ij}}}.
\end{equation}
Multiplication of the two orthogonal legs, followed by summation of the two triangle areas, yields
\begin{equation}\label{eq:Hareaalgebra}
 A^0_{ij}=\frac12\sqrt{\frac q{E_{ij}}}
 \left(h_k\xi_l^{(k)}+h_l\xi_k^{(l)}\right).
\end{equation}
The general identities~\cite[(53)--(54)]{HXZ}, in the radius convention~\eqref{eq:localmatrix}, state that
\begin{equation}\label{eq:HXZinput}
 C_{ij}=-\frac{\sqrt q}{s_is_jE_{ij}}
 \left(h_k\xi_l^{(k)}+h_l\xi_k^{(l)}\right),
 \qquad C_{ii}=-\sum_{j\ne i}\cosh l_{ij}C_{ij}.
\end{equation}
Since $s_is_j\sqrt{E_{ij}}=\sinh l_{ij}$, equations~\eqref{eq:Hareaalgebra} and~\eqref{eq:HXZinput} give~\eqref{eq:Hsignedmatrix}. The input identities are valid for general nondegenerate tetrahedra of the prescribed type; no definiteness theorem from~\cite{HXZ} has been used.
\end{proof}

For $i\ne k$ with $F_k=ijl$, define a local boundary patch in the Euclidean plane $\Pi_i\cap\mathcal U_{\widehat k}$ by
\begin{equation}\label{eq:Hlocalpatch}
 B_i^k=[Z_i,Z_{ij},Z_{ijl},Z_{il}],\qquad
 b_i^k=\AreaL(B_i^k),\qquad b_k^k=0.
\end{equation}
These are genuine face patches of the radial boundary obtained from the three support inequalities belonging to $F_k$. Here is a direct verification. The points $Z_i$, the edge poles, and the face pole satisfy those three support inequalities by~\eqref{eq:Hstrict},~\eqref{eq:Hedgebarrier}, and the support equalities. Their radial projections to $F_k$ are a vertex, points interior to the incident edges, and a point of the closed triangle. Joining these points produces the six-triangle subdivision of the face. Lifting its triangles along rays to their support planes gives exactly the patches~\eqref{eq:Hlocalpatch}. In particular, the patches cover the local radial boundary and have nonnegative area. This argument includes a face pole on an edge.

Put
\begin{equation}\label{eq:Hedgeunit}
 e_{ij}=\frac{v_j-\cosh l_{ij}v_i}{\sinh l_{ij}}\in v_i^\perp.
\end{equation}
It is the outward unit normal, inside $\Pi_i$, of the support inequality corresponding to $j$.

\begin{lemma}[Signed support-plane flux]\label{lem:Hsignedflux}
For every $i$,
\begin{equation}\label{eq:Hsignedflux}
 \sum_{j\ne i}A^0_{ij}e_{ij}+\sum_{k\ne i}b_i^kN_k=0.
\end{equation}
\end{lemma}
\begin{proof}
Work entirely in the Euclidean three-plane $\Pi_i$. Split each local patch~\eqref{eq:Hlocalpatch} into two triangles along $Z_iZ_{ijl}$ and cone them to $Z$. The six resulting oriented tetrahedra have cancelling interior faces. Their remaining faces in $\Pi_i\cap\Pi_j$ have signed area $A^0_{ij}$ and outward normal $e_{ij}$. The boundary patches in $\mathcal U_{\widehat k}$ have normals $N_k$, since $i\ne k$ implies $\ip{v_i}{N_k}=0$. The constant-field flux formula gives~\eqref{eq:Hsignedflux}. It is an identity of finite oriented chains and remains valid if a piece has zero area or if $Z$ is outside $\mathcal C$.
\end{proof}

\subsection{The actual convex dual}

Define
\begin{equation}\label{eq:Hactualcells}
 \mathcal D_i=\Pi_i\cap\mathcal P\cap\mathcal C.
\end{equation}
This is a compact convex polytope in $\Pi_i$. Indeed,
\begin{equation}\label{eq:Hcompactsection}
 \Pi_i\cap\mathcal C
 =\conv\left\{\frac{c_i}{\cosh l_{ij}}v_j:1\leq j\leq4\right\}.
\end{equation}
The vertex $Z_i=c_iv_i$ strictly satisfies the other three support inequalities by~\eqref{eq:Hstrict}. A small neighborhood of it relative to~\eqref{eq:Hcompactsection} therefore lies in $\mathcal D_i$, so every $\mathcal D_i$ has three-dimensional interior.

Let
\begin{equation}\label{eq:Hactualareas}
 \Ahat_{ij}=\AreaL(\mathcal D_i\cap\mathcal D_j),\qquad
 \bhat_i^k=\AreaL(\mathcal D_i\cap\mathcal U_{\widehat k}),\qquad
 \Delta_k=\bhat_k^k.
\end{equation}
All are nonnegative, with zero assigned to an intersection lacking a two-dimensional part. The pairwise interface lies in the spacelike plane $\Pi_i\cap\Pi_j$. The boundary sections are also spacelike, since they lie in $\Pi_i$.

Define $\Chat$ by the actual weights
\begin{equation}\label{eq:Hactualmatrix}
 \widehat w_{ij}=\frac{2\Ahat_{ij}}{\sinh l_{ij}},\qquad
 \Chat_{ij}=-\widehat w_{ij}\quad(i\ne j),\qquad
 \Chat_{ii}=\sum_{j\ne i}\widehat w_{ij}\cosh l_{ij}.
\end{equation}

\begin{lemma}\label{lem:Hactualpositive}
The actual matrix $\Chat$ is strictly positive definite.
\end{lemma}
\begin{proof}
By definition,
\begin{align}\label{eq:Hactualenergy}
 u^T\Chat u
 &=\sum_{i<j}\widehat w_{ij}
 \left[\cosh l_{ij}(u_i^2+u_j^2)-2u_iu_j\right]\notag\\
 &=\sum_{i<j}\widehat w_{ij}
 \left[(u_i-u_j)^2+(\cosh l_{ij}-1)(u_i^2+u_j^2)\right].
\end{align}
To check that the weights connect all vertices, radially project the boundary patches back to the hyperbolic tetrahedron. Along a ray $\rho x$, $x\in T\subset\HH^3$, the first point in $\mathcal P$ occurs at
\begin{equation}\label{eq:Hradial}
 \rho(x)=\max_i\frac{c_i}{-\ip x{v_i}}.
\end{equation}
The regions of the maximum are intersections of geodesic halfspaces: cross multiplication of their positive denominators gives linear inequalities, and
\[
 \ip{v_i/c_i-v_j/c_j}{v_i/c_i-v_j/c_j}
 =\tanh^2r_i+\tanh^2r_j+2\eta_{ij}\tanh r_i\tanh r_j>0.
\]
They partition $T$, and all have three-dimensional interior by the strict inequalities at $v_i$. As in Lemma~\ref{lem:Econnected}, a general-position path connects any two regions through interfaces of positive area. Radial projection between such an interface and $\mathcal D_i\cap\mathcal D_j$ is a smooth nondegenerate map, so the graph with $\Ahat_{ij}>0$ is connected.

Every $l_{ij}>0$. A summand of~\eqref{eq:Hactualenergy} with positive weight vanishes only if both endpoint values vanish. Connectivity now implies that zero energy forces $u=0$.
\end{proof}

\subsection{An area-vector identity on the boundary}

We record the Lorentzian area-vector conservation identity used in the boundary comparison.

\begin{lemma}\label{lem:areavectors}
Let two compact oriented polyhedral surfaces in a three-dimensional Lorentzian vector space have spacelike faces and the same oriented boundary. Orient each face consistently by its future unit normal. If their face areas and future normals are $(a_\alpha,N_\alpha)$ and $(a'_\beta,N'_\beta)$, respectively, then
\begin{equation}\label{eq:abstractareavectors}
 \sum_\alpha a_\alpha N_\alpha=\sum_\beta a'_\beta N'_\beta.
\end{equation}
The same assertion holds for finite oriented chains, with signed multiplicities.
\end{lemma}
\begin{proof}
The difference of the surfaces is a compact two-cycle. For any constant vector $X$, the two-form $\iota_X\omega$ obtained from the constant volume form is closed and exact in the ambient vector space. Its integral over that cycle is zero. On a spacelike face its value is, up to a common choice of orientation, $-\ip XN$ times the induced area form, because $\ip NN=-1$. Pairing the difference of the two sides of~\eqref{eq:abstractareavectors} with arbitrary $X$ therefore gives zero. Nondegeneracy of the Lorentzian product proves the identity.
\end{proof}

Let $a_k>0$ be the hyperbolic distance from $v_k$ to the opposite plane. Set
\begin{equation}\label{eq:Haltitudes}
 d_k=\sinh a_k=-\ip{v_k}{N_k}>0,\qquad
 \lambda_k=\cosh a_k=\sqrt{1+d_k^2},\qquad
 p_k=\frac{v_k+d_kN_k}{\lambda_k}.
\end{equation}
The vector $p_k$ is the unit future timelike normal obtained by projecting $v_k$ to $\mathcal U_{\widehat k}$ and normalizing. It is also the hyperbolic orthogonal projection of $v_k$ to its opposite plane; it need not be an interior point of the triangular face.

\begin{lemma}[Boundary area vectors]\label{lem:Hboundary}
For every $k$,
\begin{equation}\label{eq:Hboundarybalance}
\quad\sum_{i\ne k}(b_i^k-\bhat_i^k)v_i=\Delta_kp_k.\quad
\end{equation}
\end{lemma}
\begin{proof}
Inside the Lorentzian three-space $\mathcal U_{\widehat k}$, compare two radial surfaces over the face cone. The local surface uses only the three support inequalities indexed by $i\ne k$; its patches have areas $b_i^k$. The actual surface also includes the $k$th support inequality; its patches have areas $\bhat_i^k$, including the new patch of area $\Delta_k$.

The two surfaces have the same boundary. On an edge cone $\cone(v_i,v_j)$ of this face cone, the local boundary is the broken segment $[Z_i,Z_{ij}]\cup[Z_{ij},Z_j]$. The endpoints $Z_i,Z_j$ satisfy the $k$th inequality by~\eqref{eq:Hstrict}; $Z_{ij}$ satisfies it by~\eqref{eq:Hedgebarrier}. The inequality is linear, so it holds on the whole broken segment. Adding it changes no side boundary.

The local and actual radial graphs are consistently oriented by future normals. For their old patches, the future unit normal in $\mathcal U_{\widehat k}$ is $v_i$. For the new patch in $\Pi_k\cap\mathcal U_{\widehat k}$, it is $p_k$: the projection of $v_k$ to this three-space is $\lambda_kp_k$. Lemma~\ref{lem:areavectors} gives
\[
 \sum_{i\ne k}b_i^kv_i
 =\sum_{i\ne k}\bhat_i^kv_i+\Delta_kp_k.
\]
Coincident pieces or zero-area faces are included by additivity of oriented chains.
\end{proof}

Inside the Euclidean three-plane $\Pi_k$, the exterior unit normal to its opposite cone boundary is
\begin{equation}\label{eq:Hoppositenormal}
 \nu_k=\frac{N_k-d_kv_k}{\lambda_k}.
\end{equation}
This is the normalized projection of $N_k$ to $v_k^\perp$. For $i\ne k$, the vector $N_k$ is already tangent to $\Pi_i$ and has unit length. Consequently the ordinary constant-field flux formula on the actual polytope $\mathcal D_i\subset\Pi_i$ reads
\begin{equation}\label{eq:Hactualflux}
 \sum_{j\ne i}\Ahat_{ij}e_{ij}
 +\sum_{k\ne i}\bhat_i^kN_k+\Delta_i\nu_i=0.
\end{equation}

\subsection{The hyperbolic comparison identity}

\begin{theorem}[Hyperbolic comparison]\label{thm:Hcomparison}
For $u\in\R^4$, let $W\in\R^{3,1}$ be the unique vector such that
\begin{equation}\label{eq:Htestvector}
 u_i=-\ip W{v_i}\qquad(1\leq i\leq4).
\end{equation}
Then
\begin{equation}\label{eq:Hquadratic}
\begin{aligned}
 u^TCu={}&\sum_{i<j}\frac{2\Ahat_{ij}}{\sinh l_{ij}}
 \left[\cosh l_{ij}(u_i^2+u_j^2)-2u_iu_j\right]\\
 &+2\sum_{k=1}^4\Delta_k\tanh a_k
 \left[u_k^2+\ip W{N_k}^{\!2}\right].
 \end{aligned}
\end{equation}
In particular, $C$ is strictly positive definite.
\end{theorem}
\begin{proof}
The uniqueness of $W$ follows from linear independence of the four $v_i$. From~\eqref{eq:Hsignedmatrix},~\eqref{eq:Hedgeunit}, and~\eqref{eq:Htestvector}, we obtain
\[
 (Cu)_i=2\sum_{j\ne i}A^0_{ij}\ip W{e_{ij}},\qquad
 (\Chat u)_i=2\sum_{j\ne i}\Ahat_{ij}\ip W{e_{ij}}.
\]
Subtract~\eqref{eq:Hsignedflux} from~\eqref{eq:Hactualflux}, pair with $W$, multiply by $2u_i$, and sum over $i$. Regrouping by the boundary face gives
\begin{align}\label{eq:Hcorrectionstart}
 u^T(C-\Chat)u=2\sum_k\biggl[
 \ip W{N_k}\sum_{i\ne k}u_i(\bhat_i^k-b_i^k)
 +u_k\Delta_k\ip W{\nu_k}\biggr].
\end{align}
Write $w_k=\ip W{N_k}$. By Lemma~\ref{lem:Hboundary},
\begin{equation}\label{eq:Hmomentpaired}
 \sum_{i\ne k}u_i(\bhat_i^k-b_i^k)
 =\Delta_k\ip W{p_k}
 =\frac{\Delta_k}{\lambda_k}(-u_k+d_kw_k).
\end{equation}
Also,~\eqref{eq:Hoppositenormal} gives
\[
 \ip W{\nu_k}=\frac{w_k+d_ku_k}{\lambda_k}.
\]
The bracket in~\eqref{eq:Hcorrectionstart} therefore equals
\begin{align*}
 \frac{\Delta_k}{\lambda_k}
 \left[w_k(-u_k+d_kw_k)+u_k(w_k+d_ku_k)\right]
 =\Delta_k\frac{d_k}{\lambda_k}(w_k^2+u_k^2)
 =\Delta_k\tanh a_k(w_k^2+u_k^2).
\end{align*}
This proves~\eqref{eq:Hquadratic}. Its first line is strictly positive for $u\ne0$ by Lemma~\ref{lem:Hactualpositive}; the second line is nonnegative.
\end{proof}

\begin{proof}[Proof of Theorem~\ref{thm:matrix}]
The Euclidean statement is Corollary~\ref{cor:Eminors}. In the hyperbolic case, Theorem~\ref{thm:Hcomparison} and~\eqref{eq:hyperbolicC} give
\[
 \calA_\sigma=-S^{-1}CS^{-1}<0.
\]
Symmetry was established from~\eqref{eq:Schlaefli}.
\end{proof}

\begin{remark}\label{rem:hyperbolicarea}
The areas in~\eqref{eq:Hquadratic} are measured on spacelike affine planes. Substitution of hyperbolic areas of subsets of $T$ would change the coefficients and is not justified. The support-plane construction permits timelike, null, and spacelike common points $Z$; only the edge and face poles require the cone property proved in Lemma~\ref{lem:Hlowpoles}.
\end{remark}

\section{Curvature variations and local rigidity}\label{sec:rigidity}

Extend a local matrix by zero to the coordinates of all vertices, and write
\begin{equation}\label{eq:globalmatrix}
 \calA=\sum_{\sigma\in T}\calA_\sigma^{\ext}.
\end{equation}
Theorem~\ref{thm:matrix} implies
\begin{equation}\label{eq:globalmatrixsign}
 \begin{array}{c|c|c}
  &\text{sign of }\calA&\ker\calA\\\hline
  \text{Euclidean}&\calA\leq0&\R r\\
  \text{hyperbolic}&\calA<0&\{0\}.
 \end{array}
\end{equation}
For the Euclidean kernel, zero energy forces the restriction of a vector $x$ to each tetrahedron to be proportional to its radius vector. The ratios $x_i/r_i$ agree across every edge, so connectivity makes them constant globally. In the hyperbolic case, a nonzero global vector has a nonzero restriction to at least one tetrahedron, giving strict negativity.

\subsection{Edge curvature}

For any radius variation $\dot r$, the edge length variation is $\dot l=L_\sigma\dot r_\sigma$ on each tetrahedron. Differentiating the first equation of~\eqref{eq:curvatures} and summing by tetrahedra gives
\begin{align}\label{eq:Riccipairing}
 \sum_{ij\in E}\dot l_{ij}\dot K_{ij}
 &=-\sum_\sigma\dot r_\sigma^TL_\sigma^TJ_\sigma L_\sigma\dot r_\sigma\notag\\
 &=-\dot r^T\calA\dot r.
\end{align}
If $D\mathcal R(r)\dot r=0$, the left side vanishes. Equation~\eqref{eq:globalmatrixsign} then gives $\dot r\in\R r$ in Euclidean geometry and $\dot r=0$ in hyperbolic geometry. Common Euclidean scaling indeed leaves all dihedral angles unchanged, so this identifies the kernel exactly.

In hyperbolic geometry the derivative is injective, hence the constant rank theorem gives local injectivity. In Euclidean geometry restrict to a normalization $\sum_i r_i=s>0$. Its tangent space intersects $\R r$ trivially, so the same argument applies on the normalized admissible space. This proves parts~\textup{(i)} and~\textup{(ii)} of Theorem~\ref{thm:rigidity}.

\subsection{The scalar curvature Jacobian}

Define the discrete Hilbert--Einstein functionals by
\begin{equation}\label{eq:energies}
 \calE_E=\sum_{ij\in E}K_{ij}l_{ij},\qquad
 \calE_H=\sum_{ij\in E}K_{ij}l_{ij}-2\sum_{\sigma\in T}\Vol(\sigma).
\end{equation}
The Schlaefli identities~\eqref{eq:Schlaefli} imply, in either geometry,
\begin{equation}\label{eq:firstvariation}
 d\calE=\sum_{ij\in E}K_{ij}\,dl_{ij},\qquad
 \nabla_r\calE=\mathcal K(r).
\end{equation}
Differentiating once more gives the exact Hessian decomposition
\begin{equation}\label{eq:Hessianunified}
 D\mathcal K(r)=\Hess_r\calE
 =-\calA+\sum_{ij\in E}K_{ij}\,\Hess_r l_{ij}.
\end{equation}
The second term must be retained: the local angle matrix alone is not the scalar curvature Jacobian.

Direct differentiation of~\eqref{eq:lengths} gives the endpoint blocks
\begin{equation}\label{eq:EuclideanlengthHessian}
 \Hess_{(r_i,r_j)}l_{ij}
 =\frac{\sin^2\Phi_{ij}}{l_{ij}^3}
 \begin{pmatrix}
  r_j^2&-r_ir_j\\-r_ir_j&r_i^2
 \end{pmatrix}
 \qquad\text{in Euclidean geometry},
\end{equation}
and
\begin{equation}\label{eq:hyperboliclengthHessian}
 \Hess_{(r_i,r_j)}l_{ij}
 =\frac{\sin^2\Phi_{ij}}{\sinh^3l_{ij}}
 \begin{pmatrix}
  \cosh l_{ij}\,s_j^2&-s_is_j\\
  -s_is_j&\cosh l_{ij}\,s_i^2
 \end{pmatrix}
 \quad\text{in hyperbolic geometry}.
\end{equation}
All other entries of the edge Hessian are zero. The Euclidean block is positive semidefinite and annihilates $(r_i,r_j)^T$. The matrix inside the hyperbolic block is positive definite: its determinant is $s_i^2s_j^2\sinh^2l_{ij}>0$ and its diagonal entries are positive. When $\Phi_{ij}=0$, the whole block is zero in both geometries.

\begin{proof}[Proof of Theorem~\ref{thm:rigidity}\textup{(iii)}]
At $r^0$, condition~\eqref{eq:curvaturecondition} and the edge Hessian formulas show that the sum in~\eqref{eq:Hessianunified} is positive semidefinite. In the hyperbolic case, $-\calA>0$, so $D\mathcal K(r^0)>0$. The inverse function theorem makes $\mathcal K$ a diffeomorphism onto its image on a sufficiently small neighborhood.

In the Euclidean case, the same argument gives
\[
 \Hess\calE_E(r^0)\geq0,\qquad
 \ker\Hess\calE_E(r^0)=\R r^0.
\]
Normalize to $\Sigma_s=\{r>0:\sum_i r_i=s\}$. The Hessian is strictly positive on $T\Sigma_s$ at $r^0$ and remains so on a sufficiently small convex relative neighborhood $U\subset\Sigma_s\cap\Omega$. This follows from continuity; the curvature sign condition need not hold throughout $U$.

For distinct $r^A,r^B\in U$, put $v=r^A-r^B$. The entire segment lies in $U$, and
\begin{equation}\label{eq:localmonotonicity}
 \bigl(\mathcal K(r^A)-\mathcal K(r^B)\bigr)\cdot v
 =\int_0^1v^T\Hess\calE_E(r^B+tv)v\,dt>0.
\end{equation}
Thus the scalar curvature map is injective on $U$. Since the Euclidean scalar curvature is unchanged by common scaling, this is precisely local rigidity modulo scaling.
\end{proof}

\begin{remark}\label{rem:scope}
Only local neighborhoods are used here. The admissible space may fail to contain a segment joining two distant metrics, and the curvature sign condition at two endpoints does not imply it along that segment. Therefore the local matrix comparison does not by itself prove global rigidity for general intersection angles. The global tangential theorem of~\cite{XuGlobal} uses additional global arguments.
\end{remark}

\section{Examples and further geometric remarks}\label{sec:examples}

\begin{example}[Three negative Euclidean dual weights]\label{ex:negative}
Take tangential data with radii $(1,1,1,1/5)$. A realization is
\[
 \begin{split}
 v_1&=(-1,-1/\sqrt3,0),\qquad v_2=(1,-1/\sqrt3,0),\\
 v_3&=(0,2/\sqrt3,0),\qquad v_4=(0,0,2\sqrt6/15).
 \end{split}
\]
Its common power center is $O=(0,0,-1/\sqrt6)$. Substitution in~\eqref{eq:Esignedarea} gives
\[
 \frac{A^0_{12}}{l_{12}}=\frac{A^0_{13}}{l_{13}}=\frac{A^0_{23}}{l_{23}}
 =-\frac1{66\sqrt2},\qquad
 \frac{A^0_{14}}{l_{14}}=\frac{A^0_{24}}{l_{24}}=\frac{A^0_{34}}{l_{34}}
 =\frac5{22\sqrt2}.
\]
The eigenvalues of $Q$ are nevertheless
\[
 0,\qquad\frac{\sqrt2}{11},\qquad\frac{\sqrt2}{11},\qquad\frac{5\sqrt2}{11}.
\]
This illustrates why nonnegativity of individual signed areas is stronger than the required quadratic-form conclusion.
\end{example}

\begin{example}[A spacelike common hyperbolic dual point]\label{ex:spacelike}
Use tangential data with three base radii equal to $1$ and fourth radius $s$. Let
\[
 R_0=\operatorname{arsinh}\!\left(\frac{2\sinh1}{\sqrt3}\right)>1,
 \qquad s_0=R_0-1>0.
\]
The base triangle is equilateral of side $2$ and circumradius $R_0$. It can be realized by
\[
 v_j=(\cosh R_0,\sinh R_0\cos\theta_j,\sinh R_0\sin\theta_j,0),
 \quad\theta_j=\frac{2\pi(j-1)}3,\quad j=1,2,3.
\]
For $s>s_0$, put
\[
 v_4=(\cosh h,0,0,\sinh h),\qquad
 \cosh h=\frac{\cosh(1+s)}{\cosh R_0}>1.
\]
These vertices form a nondegenerate tetrahedron with the prescribed edge lengths. Its common support point is $Z=(A,0,0,B)$, where
\[
 A=\frac{\cosh1}{\cosh R_0},\qquad
 B=\frac{A\cosh h-\cosh s}{\sinh h}.
\]
As $s\downarrow s_0$, $h\downarrow0$. Moreover,
\[
 \cosh s_0-A
 =\sinh R_0\cosh1\,(\tanh R_0-\tanh1)>0.
\]
Hence $B\to-\infty$ and $\ip ZZ=B^2-A^2>0$ for all sufficiently small $s-s_0>0$. Thus the common point is spacelike although the tetrahedron is nondegenerate. Theorem~\ref{thm:Hcomparison} applies to these tetrahedra without a limiting or normalization argument.
\end{example}

The Euclidean comparison theorem is stated under a projection condition on a weighted tetrahedron, rather than only for sphere packings. The hyperbolic argument likewise separates the support geometry from the angle variation identity. Its geometric ingredients are strict activity of the four support planes and the cone and barrier properties of the lower-dimensional poles. These observations indicate which hypotheses must be checked before applying the same method to another discrete conformal model. No such application is assumed in the rigidity theorems proved here.

\end{document}